\documentclass[a4paper]{amsart}

\usepackage{amssymb,lmodern}

\newtheorem{theorem}{Theorem}
\newtheorem{lemma}[theorem]{Lemma}
\newtheorem{corollary}[theorem]{Corollary}

\newcommand{\R}{\mathbb{R}}
\newcommand{\capv}{\operatorname{cap}_p}

\begin{document}

\title[Uniqueness of renormalized solutions]{Uniqueness of renormalized solutions to the $p$-Laplace equation with measure data}
\author{Takanobu Hara}
\address{Mathematical Institute, Tohoku University, Sendai 980-8578, Japan}
\date{December 16, 2026}
\subjclass[2020]{Primary 35J92; Secondary 35D30, 31C45}
\keywords{Renormalized solutions, measure data, $p$-capacity, uniqueness}

\begin{abstract}
We prove uniqueness of renormalized solutions to the Dirichlet problem for the $p$-Laplace equation
with finite signed Radon measure data on arbitrary bounded open subsets of $\R^n$, for $1<p\le n$.
For two solutions $u$ and $v$ with the same datum, put $X=(u-1)_+$ and $Y=(v-1)_+$.
We show that the normalized truncation energies of $\min\{X,Y\}$ recover the positive
capacity-singular part of the datum. Rescaling at singular points and comparing $\min\{X,tY\}$
for $t\uparrow1$ establish this identity. An ordered mixed energy formula then gives vanishing
normalized Bregman divergence and hence uniqueness.
\end{abstract}

\maketitle

\section{Introduction}\label{sec:introduction}

The Dirichlet problem for the $p$-Laplace equation with measure data extends the variational problem
for the $p$-Dirichlet integral to data that need not act continuously on the energy space.
In particular, a finite measure may charge a set of zero $p$-capacity when $1<p\le n$.
The resulting solutions need not have finite energy, and the difference of two solutions cannot in general
be used directly as a test function. The uniqueness question thus involves not only strict monotonicity of
the operator but also the relation between the singular parts of the datum and the energies of the solutions
at large values.

For finite measures that vanish on sets of zero $p$-capacity, the decomposition into an integrable function
and an element of the Sobolev dual permits the formulation and uniqueness of entropy solutions
\cite[Theorems~2.1 and 3.3]{BGO}.
The renormalized formulation of \cite{DMOP} treats general finite signed measures by incorporating the
capacity-singular parts into the equation through limits at large positive and negative values.
Existence and equivalence of several formulations are established in \cite[Theorems~3.1 and 2.33]{DMOP}.
Uniqueness holds for linear equations with arbitrary finite measure data and for nonlinear equations with
diffuse data \cite[Theorem~10.1 and Remark~10.7]{DMOP}.
Comparison and minimality results for nonnegative diffuse data in weighted settings are given in
\cite[Theorem~3.1 and Proposition~3.10]{HaraSubnatural} and \cite[Theorem~3.5]{HaraTrace}.

For the $p$-Laplacian, a sufficient condition for uniqueness of two renormalized solutions $u$ and $v$ with
the same datum is
\[
\lim_{k\to\infty}\frac{1}{k}\int_{\{|u|<k,\ |v|<k\}}|\nabla u-\nabla v|^p\,dx=0
\]
(\cite[Theorem~10.4]{DMOP}). In particular, boundedness of the difference suffices \cite[Theorem~10.6]{DMOP}.
At the exponent $p=n$, uniqueness is also available in suitable spaces of distributional solutions;
see the discussion in \cite[Remark~10.8]{DMOP}.
For related comparison and uniqueness results with diffuse data in the entire space, see \cite[Section~3]{PV}.
For $p>n$, finite measures belong to the Sobolev dual by Morrey's inequality.
The analogous truncation formulation reduces to the energy formulation: for $T_k(s)=\max\{-k,\min\{k,s\}\}$, testing the truncation equations gives $\int_\Omega|\nabla T_k(u)|^p\,dx\le Ck$
and hence $\|T_k(u)\|_{L^{\infty}(\Omega)}\le C k^{1/p}<k$ for large $k$.
Thus $u$ is bounded and uniqueness follows by strict monotonicity.

In this paper, we establish uniqueness for the standard $p$-Laplace operator for general finite signed
measures, including measures concentrated on sets of zero $p$-capacity. The proof establishes the
asymptotic gradient agreement required by the uniqueness criterion through a comparison of singular
measures, without a regularity assumption on the difference of the two solutions.
This work grew out of a search for further applications of the comparison method in \cite{HaraBHP}.

\begin{theorem}\label{thm:uniqueness}
Let $\Omega$ be a bounded open subset of $\R^n$, $n\ge2$, let $1<p\le n$, and let $\mu$ be a finite signed
Radon measure on $\Omega$. Then the problem
\[
-\Delta_p u=\mu\quad\text{in }\Omega,\qquad u=0\quad\text{on }\partial\Omega,
\qquad \Delta_p u=\operatorname{div}(|\nabla u|^{p-2}\nabla u),
\]
has at most one renormalized solution in the sense of \cite[Definition~2.29]{DMOP}
(see Section~\ref{sec:truncations}).
\end{theorem}

The difficulty with singular measures can be seen from the fact that the normalized energies of
the truncations of two solutions recover the same singular measure, but this equality does not by itself
control the difference of the truncated gradients. We introduce a third function, the minimum of the two
shifted positive parts $X=(u-1)_+$ and $Y=(v-1)_+$, and prove
that its normalized energy recovers the positive capacity-singular part
of the datum as well (Theorem~\ref{thm:preservation}).
Taking a minimum can create a diffuse reaction. Only the capacity-singular part of its measure
needs to be identified.
The negative parts are treated by changing the signs of the solutions.

Two properties of the energies make this identification possible. First, for ordered functions,
a mixed flux integral recovers the normalized energy measure of the smaller function, from which an
order relation for the limiting measures follows (Lemma~\ref{lem:ordered-energy}).
Second, integrating the difference tests over complementary multipliers gives a symmetric, integrable
density measuring the failure of $Y\nabla X=X\nabla Y$ (Lemma~\ref{lem:relative-energy}).
At almost every point with respect to the singular measure, the integral
of this density becomes negligible relative to the singular mass and the flux used to normalize the rescalings.

The rescalings must retain a nonzero measure in the limit. We use the Hausdorff dimension bound for sets
of zero $p$-capacity to select radii at which the flux of the rescaled functions has subvolume growth on large
balls. If the limiting measure were zero, the compactness and energy estimates in
Section~\ref{sec:local-compactness} would give entire weak $p$-harmonic functions after subtraction of
medians. The interior gradient estimate and the growth bound would force these functions to be constant,
contrary to the normalization (Lemma~\ref{lem:nonzero-limit-measure}). With a nonzero limiting measure,
the relative energy estimate forces proportionality when the rescaled values have finite limits, and the
common equation identifies the factor. If the larger median diverges, ordering the medians selects the
same branch of the minimum for every fixed rational multiplier below one. In both cases, the order of
the singular measures gives the required equality at multiplier one.
The measure identity and the mixed flux integral then give vanishing of the normalized Bregman divergence.
Strict convexity and homogeneity yield the asymptotic gradient agreement in the uniqueness criterion above.
We conclude by testing with cutoffs in both solution values and using the zero Sobolev boundary condition.

\section{Renormalized solutions and truncation identities}\label{sec:truncations}

We recall the formulation of renormalized solutions in terms of the equations for their truncations.
We then separate the positive and negative parts at a fixed height and recover the corresponding
parts of the capacity-singular measure from the energies of the truncations.
The equations for the shifted positive parts contain diffuse measures that may depend on the solution,
but their singular parts in the limit are prescribed by the datum.

Let $\Omega$ be a bounded open subset of $\R^n$, $n\ge2$, and let $1<p\le n$.
Set $A(\xi)=|\xi|^{p-2}\xi$ for $\xi\in\R^n$, with $A(0)=0$.
For a finite signed Radon measure $\mu$ on $\Omega$, consider the problem
\begin{equation}\label{eq:problem}
\begin{cases}
-\operatorname{div}A(\nabla u)=\mu &\text{in }\Omega,\\
u=0 &\text{on }\partial\Omega.
\end{cases}
\end{equation}
The equation and the boundary condition are understood in the sense of renormalized solutions specified below.

For a compact set $K\subset\Omega$, define
\[
\capv(K,\Omega)=\inf\left\{\int_{\Omega}|\nabla\varphi|^p\,dx:
\varphi\in C_c^\infty(\Omega),\ \varphi\ge1\text{ on }K\right\}.
\]
The capacity is extended to open sets by inner regularization and to arbitrary sets by outer regularization.
A property holds quasi-everywhere if its exceptional set has zero $p$-capacity.
A finite signed measure is diffuse if its total variation vanishes on sets of zero $p$-capacity.
We use the unique decomposition
\begin{equation}\label{eq:decomposition}
\mu=\mu_0+\mu_s^+-\mu_s^-,
\end{equation}
where $\mu_0$ is diffuse and $\mu_s^+$ and $\mu_s^-$ are mutually singular nonnegative measures concentrated
on sets of zero $p$-capacity (\cite[Proposition~2.6]{DMOP}). In integrations against diffuse measures,
Sobolev functions are represented by their quasicontinuous representatives.
Convergence of finite measures is called narrow convergence if it holds against every bounded continuous
function on $\Omega$.

For $k>0$ and $s\in\R$, write $T_k(s)=\max\{-k,\min\{k,s\}\}$ and $s_+=\max\{s,0\}$.
If a measurable function $u$ is finite almost everywhere and $T_k(u)\in W_0^{1,p}(\Omega)$ for every $k>0$,
there is a unique measurable vector field $\nabla u$, up to equality almost everywhere, such that
\begin{equation}\label{eq:generalized-gradient}
\nabla T_k(u)=\mathbf{1}_{\{|u|<k\}}\nabla u
\quad\text{almost everywhere in }\Omega
\end{equation}
for every $k>0$ (\cite[Definition~2.9]{DMOP}). The use of a strict inequality in the indicator is justified
by the vanishing of the Sobolev gradient on level sets.
The field $\nabla u$ need not be locally integrable.

We use the definition of renormalized solutions in \cite[Definition~2.29 and Theorem~2.33]{DMOP}.
A measurable function $u$, finite almost everywhere, is a renormalized solution to \eqref{eq:problem} if
$T_k(u)\in W_0^{1,p}(\Omega)$ for every $k>0$,
\begin{equation}\label{eq:flux-integrability}
|\nabla u|^{p-1}\in L^q(\Omega)\quad\text{for every }1\le q<\frac{n}{n-1},
\end{equation}
and for each $k>0$ there exist nonnegative finite diffuse measures $\lambda_{u,k}^+$ and $\lambda_{u,k}^-$,
concentrated on $\{u=k\}$ and $\{u=-k\}$, respectively, such that
\begin{equation}\label{eq:level-measure-convergence}
\lambda_{u,k}^+\to\mu_s^+,\qquad \lambda_{u,k}^-\to\mu_s^-
\quad\text{narrowly as }k\to\infty,
\end{equation}
and
\begin{equation}\label{eq:truncation}
\int_{\Omega}A(\nabla T_k(u))\cdot\nabla\varphi\,dx
=\int_{\{|u|<k\}}\varphi\,d\mu_0
+\int_{\Omega}\varphi\,d\lambda_{u,k}^+-\int_{\Omega}\varphi\,d\lambda_{u,k}^-
\end{equation}
for every $\varphi\in W_0^{1,p}(\Omega)\cap L^{\infty}(\Omega)$.
Here and below, level sets are defined using the representative obtained from the compatible
quasicontinuous representatives of the truncations. This representative is finite quasi-everywhere
by \cite[Remark~2.31]{DMOP}.
Solutions are identified up to equality almost everywhere; their representatives then agree
quasi-everywhere by uniqueness of the quasicontinuous representatives of all integer truncations.
In particular, the restriction of $\mu_0$ to $\{|u|<k\}$ tends to $\mu_0$ in total variation.
By \eqref{eq:generalized-gradient} and \eqref{eq:flux-integrability}, $A(\nabla T_k(u))\to A(\nabla u)$
in $L^1(\Omega;\R^n)$. Thus \eqref{eq:truncation} also gives $-\operatorname{div}A(\nabla u)=\mu$
in distributions.

Test \eqref{eq:truncation} at heights $k$ and $L>k$ with $T_k(u_+)/k$.
The left-hand sides coincide, since the gradient of the test function vanishes outside $\{0<u<k\}$.
On the positive level sets at heights $k$ and $L$ the test function equals one, and on the negative
level sets it vanishes. Subtraction and \eqref{eq:level-measure-convergence} as $L\to\infty$ give
\[
\lambda_{u,k}^+(\Omega)=\mu_s^+(\Omega)+\mu_0(\{u\ge k\}).
\]
Applying this identity also to $-u$ and testing \eqref{eq:truncation} with $T_k(u)$ yields, for every $k>0$,
\begin{equation}\label{eq:energy-bound}
\int_{\Omega}|\nabla T_k(u)|^p\,dx
=\int_{\Omega}T_k(u)\,d\mu_0+k(\mu_s^++\mu_s^-)(\Omega)\le k|\mu|(\Omega).
\end{equation}

The following lemma identifies the two singular measures separately, rather than only their sum.

\begin{lemma}\label{lem:positive-part}
Let $u$ be a renormalized solution to \eqref{eq:problem} and set $X=(u-1)_+$ and $X_k=T_k(X)$ for $k>0$.
Then $X_k\in W_0^{1,p}(\Omega)$, $|\nabla X|^{p-1}\in L^1(\Omega)$, and
\begin{equation}\label{eq:positive-truncation}
-\operatorname{div}A(\nabla X_k)=b_{X,k}+\lambda_{u,k+1}^+
\quad\text{in }\Omega,
\end{equation}
where the equality holds against every function in $W_0^{1,p}(\Omega)\cap L^{\infty}(\Omega)$ and
\[
b_{X,k}=\mathbf{1}_{\{1\le u<k+1\}}\mu_0-\lambda_{u,1}^+.
\]
In particular, $|b_{X,k}|\le |\mu_0|+\lambda_{u,1}^+$ and $b_{X,k}\to b_X$ in total variation as $k\to\infty$,
where $b_X=\mathbf{1}_{\{u\ge1\}}\mu_0-\lambda_{u,1}^+$.
Moreover,
\begin{gather}
-\operatorname{div}A(\nabla X)=b_X+\mu_s^+\quad\text{in distributions},\label{eq:positive-equation}\\
\frac{1}{k}|\nabla X_k|^p\,dx\to\mu_s^+\quad\text{narrowly as }k\to\infty.\label{eq:positive-energy}
\end{gather}
\end{lemma}

\begin{proof}
Since $X_k=(T_{k+1}(u)-1)_+$, the chain rule gives $X_k\in W_0^{1,p}(\Omega)$ and
$\nabla X_k=\mathbf{1}_{\{1<u<k+1\}}\nabla u$ almost everywhere.
Consequently $\nabla X=\mathbf{1}_{\{u>1\}}\nabla u$, and the asserted integrability follows from
\eqref{eq:flux-integrability}.

Define $H(s)=\min\{1,s_+\}$. For $\varphi\in W_0^{1,p}(\Omega)\cap L^{\infty}(\Omega)$,
subtract \eqref{eq:truncation} at height $1$ from that at height $k+1$, using $H(u)\varphi$ as test function
in both equations. The test is admissible since $H(u)=(T_1(u))_+$. The difference of the fluxes equals
$A(\nabla X_k)$ on $\{u>1\}$ and vanishes on $\{|u|<1\}$. On $\{u<-1\}$ both $H(u)$ and its gradient vanish.
The terms involving $\nabla H(u)$ therefore cancel, leaving $\int_{\Omega}A(\nabla X_k)\cdot\nabla\varphi\,dx$.
On the right-hand side, $H(u)$ vanishes on the negative level sets and equals one on the positive level sets
at heights $1$ and $k+1$. The difference of the restrictions of $\mu_0$, multiplied by $H(u)$, is
$\mathbf{1}_{\{1\le u<k+1\}}\mu_0$. This proves \eqref{eq:positive-truncation}.

The measures $b_{X,k}$ have the asserted common diffuse bound. Since $u$ is finite $|\mu_0|$-almost everywhere,
$|b_{X,k}-b_X|(\Omega)\to0$. Also, $A(\nabla X_k)\to A(\nabla X)$ in $L^1(\Omega;\R^n)$ by dominated convergence.
Passing to the limit in \eqref{eq:positive-truncation} with a smooth compactly supported test function yields
\eqref{eq:positive-equation}.

To recover $\mu_s^+$ from the energies, take $\varphi\in C_c^\infty(\Omega)$ and test
\eqref{eq:positive-truncation} with $\varphi X_k/k$. This test also belongs to
$W_0^{1,p}(\Omega)\cap L^{\infty}(\Omega)$ when $\varphi=1$. Since $X_k=k$ on the set carrying
$\lambda_{u,k+1}^+$, we obtain
\[
\begin{aligned}
\frac{1}{k}\int_{\Omega}\varphi|\nabla X_k|^p\,dx
={}&\int_{\Omega}\varphi\,d\lambda_{u,k+1}^+
+\int_{\Omega}\frac{\varphi X_k}{k}\,db_{X,k}\\
&-\int_{\Omega}\frac{X_k}{k}A(\nabla X_k)\cdot\nabla\varphi\,dx.
\end{aligned}
\]
The second term tends to zero by dominated convergence with respect to $|\mu_0|+\lambda_{u,1}^+$,
since $X_k/k\le1$ and $X$ is finite quasi-everywhere. The last term tends to zero by dominated convergence
with respect to $|\nabla X|^{p-1}\,dx$. Hence the left-hand side converges to $\int_{\Omega}\varphi\,d\mu_s^+$
by \eqref{eq:level-measure-convergence}.
With $\varphi=1$ the same calculation gives convergence of the total masses.
Since the energy measures and $\mu_s^+$ are nonnegative, convergence against smooth compactly supported
functions together with convergence of the total masses implies narrow convergence
(\cite[Remark~2.3]{DMOP}).
This proves \eqref{eq:positive-energy}.
\end{proof}

The estimates for the negative part are obtained by applying Lemma~\ref{lem:positive-part} to $-u$ with datum $-\mu$.
Indeed, $A$ is odd, and the measures in \eqref{eq:truncation} for $-u$ are obtained by interchanging
$\lambda_{u,k}^+$ and $\lambda_{u,k}^-$. In particular, the energy measures
$k^{-1}|\nabla T_k((-u-1)_+)|^p\,dx$ converge narrowly to $\mu_s^-$.

\section{Singular measures associated with minima}\label{sec:minima}

Let $u$ and $v$ be renormalized solutions to \eqref{eq:problem} with the same datum $\mu$.
Throughout this section, set
\[
X=(u-1)_+,\qquad Y=(v-1)_+,\qquad \sigma=\mu_s^+.
\]
For a nonnegative function $Z$ with Sobolev truncations, write $Z_k=T_k(Z)$.
For $t>0$, the minimum $W_t=\min\{X,tY\}$ may have a different diffuse measure from $X$.
We identify the capacity-singular part of $-\operatorname{div}A(\nabla W_t)$ by means of the energies
of its truncations and prove an order property for these measures.
We also estimate the relative gradients by a single symmetric density.

Set $F(\xi)=|\xi|^p/p$ and define the Bregman divergence of $F$ and its symmetrization by
\begin{align*}
D_F(\xi,\zeta)&=F(\xi)-F(\zeta)-A(\zeta)\cdot(\xi-\zeta),\\
B(\xi,\zeta)&=D_F(\xi,\zeta)+D_F(\zeta,\xi)
=(A(\xi)-A(\zeta))\cdot(\xi-\zeta).
\end{align*}
Both quantities are nonnegative by convexity of $F$, and vanish precisely when $\xi=\zeta$.
In the following measure limits, local weak convergence means convergence against continuous
compactly supported functions on $\Omega$.

\begin{lemma}\label{lem:minimum-measure}
Fix $t>0$ and let $Z$ be any of $X$, $tY$, and $W_t$.
Then $Z_k\in W_0^{1,p}(\Omega)$ for every $k>0$ and $|\nabla Z|^{p-1}\in L^1(\Omega)$.
The distributions
\[
\rho_{Z,k}=-\operatorname{div}A(\nabla Z_k)
\]
are locally finite signed diffuse measures. More precisely, with
\[
b=2|\mu_0|+\lambda_{u,1}^++\lambda_{v,1}^+,
\]
one has
\begin{equation}\label{eq:minimum-lower-bound}
\rho_{Z,k}\ge-\max\{1,t^{p-1}\}b
\end{equation}
for every $k>0$. As $k\to\infty$, $\rho_{Z,k}$ converges locally weakly to a locally finite
signed measure $\rho_Z=-\operatorname{div}A(\nabla Z)$.
\end{lemma}

\begin{proof}
The identity $(W_t)_k=\min\{X_k,tY_{k/t}\}$ gives the Sobolev property and, by the chain rule,
$|\nabla W_t|^{p-1}\le |\nabla X|^{p-1}+t^{p-1}|\nabla Y|^{p-1}$ almost everywhere.
The representatives of all three functions are finite quasi-everywhere, since the same holds for $u$ and $v$.
Lemma~\ref{lem:positive-part} and the homogeneity of $A$ give \eqref{eq:minimum-lower-bound} for $X$ and $tY$.
To prove it for $W_t$, fix $k>0$ and $\varepsilon>0$, and put
$H_\varepsilon(s)=T_\varepsilon(s_+)/\varepsilon$.
For a nonnegative $\varphi\in C_c^\infty(\Omega)$, test the equations for $X_k$ and $tY_{k/t}$ with
$\varphi H_\varepsilon(tY_{k/t}-X_k)$ and $\varphi(1-H_\varepsilon(tY_{k/t}-X_k))$, respectively.
Adding the equations yields
\[
\begin{aligned}
&\int_{\Omega}\big[H_\varepsilon(tY_{k/t}-X_k)A(\nabla X_k)
 +(1-H_\varepsilon(tY_{k/t}-X_k))A(t\nabla Y_{k/t})\big]\cdot\nabla\varphi\,dx\\
&\qquad\ge-\max\{1,t^{p-1}\}\int_{\Omega}\varphi\,db
 +\int_{\Omega}\varphi H_\varepsilon'(tY_{k/t}-X_k)B(\nabla X_k,t\nabla Y_{k/t})\,dx.
\end{aligned}
\]
The terms involving $H_\varepsilon'$ combine to give the last integral, which is nonnegative by monotonicity.
The nonnegative level measures in the two equations can be dropped in the lower bound.
As $\varepsilon\to0$, the vector field in brackets tends almost everywhere to $A(\nabla (W_t)_k)$:
on the equality set of the two truncations their gradients coincide almost everywhere.
The field is dominated by $|\nabla X_k|^{p-1}+t^{p-1}|\nabla Y_{k/t}|^{p-1}$, and the last term is nonnegative.
Thus $\rho_{W_t,k}+\max\{1,t^{p-1}\}b$ is a positive distribution and hence a Radon measure.

For completeness, consider a function $z\in W^{1,p}_{\mathrm{loc}}(\Omega)$ for which
$\nu=-\operatorname{div}A(\nabla z)$ is a locally finite signed measure. Then $\nu$ is diffuse,
and the equation holds for bounded Sobolev tests with compact support in $\Omega$.
Indeed, for a compact set $K\subset\Omega$ of zero $p$-capacity, choose smooth functions $0\le\psi_j\le1$
that equal one on neighborhoods of $K$, have supports in shrinking relatively compact neighborhoods of $K$,
and tend to zero in $W_0^{1,p}(\Omega)$. Such functions are obtained by a smooth scalar cutoff of capacity
competitors and multiplication by spatial cutoffs, choosing the competitors sufficiently small in norm.
Since $A(\nabla z)\in L^{p/(p-1)}_{\mathrm{loc}}(\Omega;\R^n)$, H\"{o}lder's inequality and dominated convergence give
\[
\nu(K)=\lim_{j\to\infty}\int_{\Omega}\psi_j\,d\nu
=\lim_{j\to\infty}\int_{\Omega}A(\nabla z)\cdot\nabla\psi_j\,dx=0.
\]
Applying this conclusion to compact subsets of the positive and negative parts of a Hahn decomposition
and using inner regularity shows that $|\nu|$ vanishes on sets of zero capacity. Convolution of a bounded
Sobolev test with compact support gives uniformly bounded smooth tests with supports in a fixed compact
subset of $\Omega$, converging strongly in $W^{1,p}(\Omega)$ and, along a subsequence, quasi-everywhere.
Both sides of the equation then converge. In particular, this argument applies to each $Z_k$.

Finally, $A(\nabla Z_k)\to A(\nabla Z)$ in $L^1(\Omega;\R^n)$ by dominated convergence.
The common lower bound \eqref{eq:minimum-lower-bound} implies that the distributional limit $\rho_Z$
is a locally finite signed measure. For every compact subset of $\Omega$, the masses of the positive
measures $\rho_{Z,k}+\max\{1,t^{p-1}\}b$ are uniformly bounded, as follows by testing with a fixed
smooth cutoff equal to one on that subset. Consequently, distributional convergence implies local weak
convergence of $\rho_{Z,k}$ to $\rho_Z$.
\end{proof}

The preceding lemma applies separately to every multiplier $t>0$.
The next lemma identifies the part of $\rho_Z$ not recovered from its restrictions to finite height sets.
The mixed integral in its conclusion is essential: it identifies the same measure even when the second
factor in the integrand is the gradient of a different, ordered function.

\begin{lemma}\label{lem:ordered-energy}
For each $Z$ among $X$, $tY$, and $W_t$, $t>0$, there exists a locally finite signed diffuse measure $\rho_Z^{\mathrm{dif}}$
such that
\begin{equation}\label{eq:finite-height-restriction}
\rho_{Z,l}\big|_{\{Z<k\}}=\rho_Z^{\mathrm{dif}}\big|_{\{Z<k\}}
\end{equation}
for every $l\ge k>0$. Set $\gamma_Z=\rho_Z-\rho_Z^{\mathrm{dif}}$.
Then
\begin{equation}\label{eq:ordered-self-energy}
\frac{1}{k}|\nabla Z_k|^p\,dx\to\gamma_Z
\end{equation}
locally weakly as $k\to\infty$, and $\gamma_Z\ge0$.
If $Z$ and $P$ are any two functions from this collection such that $Z\le P$ quasi-everywhere, then
\begin{equation}\label{eq:ordered-mixed-energy}
\frac{1}{k}A(\nabla Z_k)\cdot\nabla P_k\,dx\to\gamma_Z
\end{equation}
locally weakly. In particular,
\[
\frac{p}{k}D_F(\nabla P_k,\nabla Z_k)\,dx\to\gamma_P-\gamma_Z\ge0
\quad\text{locally weakly in }\Omega.
\]
\end{lemma}

\begin{proof}
Fix $Z$ and $l\ge k>0$. Test the equation for $Z_l$ with $\varphi(1-Z_k/k)$,
where $\varphi\in C_c^\infty(\Omega)$. Both terms in the gradient of the test function vanish almost everywhere
on $\{Z\ge k\}$. On $\{Z<k\}$, $\nabla Z_l=\nabla Z_k$ almost everywhere. Hence
\[
(1-Z_k/k)\rho_{Z,l}=(1-Z_k/k)\rho_{Z,k}
\]
as locally finite measures. The multiplying factor is positive quasi-everywhere on $\{Z<k\}$, and both
measures are diffuse. Restriction to the sets where the factor is at least $1/j$, followed by $j\to\infty$,
gives equality of the restrictions to $\{Z<k\}$.

Let $C=\max\{1,t^{p-1}\}$ for a fixed multiplier associated with $Z$ (take $t=1$ for $X$).
The positive measures $(\rho_{Z,j}+Cb)|_{\{Z<j\}}$, for positive integers $j$, are consistent on the
increasing sets $\{Z<j\}$. Their increasing limit is locally finite by the uniform local mass bound in the proof
of Lemma~\ref{lem:minimum-measure}. It is diffuse, as is each of these measures.
Subtracting $Cb$ defines $\rho_Z^{\mathrm{dif}}$. Since $Z$ is finite quasi-everywhere, the union of these sets has full
measure for $b$ and for each $\rho_{Z,l}$. The equality of the restrictions just proved yields
\eqref{eq:finite-height-restriction} for all real $l\ge k>0$.
In using restrictions, the functions are taken in their quasicontinuous truncation representatives,
with Borel versions chosen outside a set of zero capacity.

Now suppose $Z\le P$ quasi-everywhere. Fix $\varphi\in C_c^\infty(\Omega)$ and test the equation for
$Z_l$, $l>k$, with $\varphi(1-P_k/k)$. The test function is zero on $\{P\ge k\}$, and on $\{P<k\}$
one has $Z<k$. By \eqref{eq:finite-height-restriction}, the right-hand side can be integrated against $\rho_Z^{\mathrm{dif}}$.
On the set where either $1-P_k/k$ or $\nabla P_k$ is nonzero, the flux of $Z_l$ can be replaced by that of $Z_k$.
Thus
\begin{equation}\label{eq:ordered-test-identity}
\begin{aligned}
\frac{1}{k}\int_{\Omega}\varphi A(\nabla Z_k)\cdot\nabla P_k\,dx
={}&\int_{\Omega}(1-P_k/k)A(\nabla Z_k)\cdot\nabla\varphi\,dx\\
&-\int_{\Omega}\varphi(1-P_k/k)\,d\rho_Z^{\mathrm{dif}}.
\end{aligned}
\end{equation}
Since $P$ is finite quasi-everywhere and $\rho_Z^{\mathrm{dif}}$ is locally finite and diffuse, the last integral converges
to $\int_{\Omega}\varphi\,d\rho_Z^{\mathrm{dif}}$ by dominated convergence.
The first integral converges to $\int_{\Omega}A(\nabla Z)\cdot\nabla\varphi\,dx$ by the same theorem,
using $|\nabla Z|^{p-1}\in L^1(\Omega)$.
Hence the left-hand side of \eqref{eq:ordered-test-identity} tends to $\int_{\Omega}\varphi\,d\gamma_Z$.
Taking $P=Z$ proves distributional convergence of the nonnegative energy measures to $\gamma_Z$.
In particular, $\gamma_Z\ge0$, the energies have uniformly bounded masses on compact subsets of $\Omega$,
and the convergence in \eqref{eq:ordered-self-energy} is locally weak.

By Young's inequality, the absolute density in \eqref{eq:ordered-mixed-energy} is bounded by
$((p-1)|\nabla Z_k|^p+|\nabla P_k|^p)/(pk)$. Thus \eqref{eq:ordered-self-energy} gives locally uniform
total variation bounds, and the distributional convergence in \eqref{eq:ordered-mixed-energy} is locally weak.
The identity
\[
pD_F(\xi,\zeta)=|\xi|^p+(p-1)|\zeta|^p-pA(\zeta)\cdot\xi
\]
now gives the asserted limit by \eqref{eq:ordered-self-energy} and \eqref{eq:ordered-mixed-energy}.
Nonnegativity proves the order relation.

\end{proof}

\begin{corollary}\label{cor:minimum-singular-part}
For every $t>0$ there is a nonnegative measurable function $f_t$ such that
\begin{equation}\label{eq:minimum-decomposition}
-\operatorname{div}A(\nabla W_t)=\rho_{W_t}^{\mathrm{dif}}+f_t\sigma,
\qquad 0\le f_t\le\min\{1,t^{p-1}\}\quad\text{$\sigma$-almost everywhere}.
\end{equation}
Moreover, if $0<s<t$, then $f_s\le f_t$ $\sigma$-almost everywhere.
The measures $\rho_{W_t}^{\mathrm{dif}}$ and $f_t\sigma$ are respectively the diffuse and capacity-singular parts of
$-\operatorname{div}A(\nabla W_t)$.
\end{corollary}

\begin{proof}
Lemma~\ref{lem:positive-part} and \eqref{eq:ordered-self-energy} give $\gamma_X=\sigma$.
Since $(tY)_k=tY_{k/t}$, the energy measure of $(tY)_k$, divided by $k$, is $t^{p-1}$ times
that of $Y_{k/t}$ divided by $k/t$. Thus $\gamma_{tY}=t^{p-1}\sigma$.
As $W_t\le X$ and $W_t\le tY$, Lemma~\ref{lem:ordered-energy} implies
\[
0\le\gamma_{W_t}\le\min\{1,t^{p-1}\}\sigma.
\]
The Radon--Nikodym theorem gives $\gamma_{W_t}=f_t\sigma$ with the asserted bounds.
In particular, this measure is concentrated on a set of zero capacity, whereas $\rho_{W_t}^{\mathrm{dif}}$ is diffuse.
This proves the decomposition. If $s<t$, then $W_s\le W_t$, so the same lemma gives the monotonicity of
$f_t$ in the stated almost everywhere sense.
\end{proof}

In the subsequent use of \eqref{eq:minimum-decomposition}, only positive rational multipliers are needed.
The bounds and order relations for all such multipliers therefore hold outside a single set of zero $\sigma$-measure.
No assertion of continuity of $f_t$ in $t$ is required.

\begin{lemma}\label{lem:relative-energy}
Let $M_+=\mu^+(\Omega)$, where $\mu^+$ denotes the positive part of the full datum $\mu$.
For $0<s<1$ and $\varepsilon>0$,
\begin{equation}\label{eq:difference-strip}
\int_{\{|(1-s)X-sY|<\varepsilon\}}B((1-s)\nabla X,s\nabla Y)\,dx
\le 2M_+\varepsilon\big((1-s)^{p-1}+s^{p-1}\big).
\end{equation}
Define
\begin{equation}\label{eq:relative-density}
G[X,Y]=\frac{B(Y\nabla X,X\nabla Y)}{(X+Y)^{p+1}}\quad\text{on }\{X+Y>0\},
\end{equation}
and set $G[X,Y]=0$ elsewhere. Then
\begin{equation}\label{eq:relative-density-bound}
\int_{\Omega}G[X,Y]\,dx\le\frac{2M_+}{p}.
\end{equation}
\end{lemma}

\begin{proof}
With $E=\{1\le u<l+1\}$ and $H=\{u\ge l+1\}$, the level mass identity preceding \eqref{eq:energy-bound} gives
\[
|b_{X,l}|(\Omega)+\lambda_{u,l+1}^+(\Omega)
\le 2\big(\mu_s^+(\Omega)+\mu_0^+(E)+\mu_0(H)\big)\le 2M_+.
\]
Here $\mu_0^+$ is the positive part of $\mu_0$, and the last bound follows from $\mu^+=\mu_0^++\mu_s^+$ and disjointness of $E$ and $H$.
The same bound holds for $Y$. Test the difference of the equations for $(1-s)X_l$ and $sY_l$
from Lemma~\ref{lem:positive-part} with $T_\varepsilon((1-s)X_l-sY_l)$, which belongs to
$W_0^{1,p}(\Omega)\cap L^{\infty}(\Omega)$. Homogeneity of $A$ gives \eqref{eq:difference-strip}
for the truncations, and Fatou's lemma gives \eqref{eq:difference-strip} as $l\to\infty$.

Integrate \eqref{eq:difference-strip} over $0<s<1$ and divide by $2\varepsilon$.
At each point where $X,Y>0$, the interval in $s$ on which $|(1-s)X-sY|<\varepsilon$
is eventually centered at $X/(X+Y)$ with length $2\varepsilon/(X+Y)$.
By continuity and joint $p$-homogeneity of $B$, the normalized inner integral converges to $G[X,Y]$.
On $\{XY=0\}$ the density vanishes almost everywhere by locality of the truncated gradients.
Tonelli's theorem and Fatou's lemma now give \eqref{eq:relative-density-bound}, since
$\int_0^1((1-s)^{p-1}+s^{p-1})\,ds=2/p$.
\end{proof}

For any nonnegative functions with local Sobolev truncations, we use $G$ as defined in
\eqref{eq:relative-density}, with zero value where both functions vanish. It is symmetric and satisfies
$G[aX,aY]=a^{p-1}G[X,Y]$ for $a>0$.

\section{Local compactness for equations with measure data}\label{sec:local-compactness}

We establish compactness after subtraction of a median, under local bounds for the measures and the
fluxes. The convergence of the fluxes identifies the distributional equations for the limits.
When the measures tend to zero in total variation, an iteration on the height intervals gives local
$p$-integrability of the gradient. We also prove a logarithmic estimate for nonnegative functions
when only the negative parts of the measures tend to zero.

In this section, write $B_R=B(0,R)\subset\R^n$ and let $R_j\to\infty$.
For a real-valued measurable function $z$ on $B_1$, a median is a number $m$ such that each of
$\{z>m\}\cap B_1$ and $\{z<m\}\cap B_1$ has Lebesgue measure at most $|B_1|/2$.
We omit finitely many indices when necessary so that the balls used in a local estimate are contained in $B_{R_j}$.

\begin{lemma}\label{lem:local-compactness}
Let $z_j\in W^{1,p}_{\mathrm{loc}}(B_{R_j})$ and suppose that $-\operatorname{div}A(\nabla z_j)=\nu_j$
in distributions, where $\nu_j$ is a locally finite signed Radon measure. Assume that for each $R\ge1$
there is a constant $C_R$ such that, for all sufficiently large $j$,
\begin{equation}\label{eq:local-flux-measure-bound}
\int_{B_R}|\nabla z_j|^{p-1}\,dx+|\nu_j|(B_R)\le C_R.
\end{equation}
Let $m_j$ be a median of $z_j$ on $B_1$ and set $h_j=z_j-m_j$.
There are a subsequence and a function $h$, finite almost everywhere in $\R^n$, such that
$T_k(h)\in W^{1,p}_{\mathrm{loc}}(\R^n)$ for every $k>0$, zero is a median of $h$ on $B_1$, and
\begin{equation}\label{eq:local-ae-convergence}
h_j\to h,\qquad \nabla h_j\to\nabla h\quad\text{almost everywhere in }\R^n.
\end{equation}
Here $\nabla h$ is the generalized gradient defined by the truncations as in \eqref{eq:generalized-gradient}.
Along the same subsequence,
\begin{equation}\label{eq:local-flux-convergence}
A(\nabla h_j)\to A(\nabla h),\qquad
|\nabla h_j|^{p-1}\to|\nabla h|^{p-1}\quad\text{in }L^1_{\mathrm{loc}}(\R^n).
\end{equation}
If $\nu_j\to\nu$ in distributions along this subsequence, then $-\operatorname{div}A(\nabla h)=\nu$
in distributions.
\end{lemma}

\begin{proof}
The local testing argument in the proof of Lemma~\ref{lem:minimum-measure} applies to each $z_j$
on $B_{R_j}$.

Fix $R\ge1$ and choose $\eta\in C_c^\infty(B_{2R})$ such that $0\le\eta\le1$ and $\eta=1$ on $B_R$.
Testing with $\eta T_k(h_j)$ yields
\[
\int_{B_{2R}}\eta|\nabla T_k(h_j)|^p\,dx
=\int_{B_{2R}}\eta T_k(h_j)\,d\nu_j
-\int_{B_{2R}}T_k(h_j)A(\nabla h_j)\cdot\nabla\eta\,dx.
\]
Hence \eqref{eq:local-flux-measure-bound} gives
\begin{equation}\label{eq:local-truncation-bound}
\int_{B_R}|\nabla T_k(h_j)|^p\,dx\le C_R k\qquad(k>0).
\end{equation}
In the rest of the proof, the constants denoted by $C_R$ may change from one occurrence to another
but are independent of the indices and the truncation heights.

Set $q=n/(n-p)$ if $p<n$, and fix any $q>1$ if $p=n$.
The Sobolev--Poincar\'{e} inequality on $B_R$ with exponent $pq$ applies separately to the positive and
negative parts of $T_k(h_j)$, since each vanishes on a subset of $B_1$ of measure at least $|B_1|/2$.
In particular, for a constant depending on $n$, $p$, $R$, and $q$,
\begin{equation}\label{eq:median-sobolev}
\left(\int_{B_R}|T_k(h_j)|^{pq}\,dx\right)^{1/q}
\le C_R\int_{B_R}|\nabla T_k(h_j)|^p\,dx.
\end{equation}
This version follows from the usual Sobolev--Poincar\'{e} inequality with subtraction of the average,
by bounding the average using the zero set. The two parts can be combined by the triangle inequality in $L^q$.
Since $|T_k(h_j)|=k$ on $\{|h_j|\ge k\}$, we obtain
\begin{equation}\label{eq:local-height-tail}
|B_R\cap\{|h_j|\ge k\}|\le C_R k^{-(p-1)q}.
\end{equation}
On $B_R\cap\{k<|h_j|<2k\}$, H\"{o}lder's inequality with
\eqref{eq:local-truncation-bound} at height $2k$ and \eqref{eq:local-height-tail} gives
\[
\int_{B_R\cap\{k<|h_j|<2k\}}|\nabla h_j|^{p-1}\,dx
\le C_R k^{-(p-1)(q-1)/p}.
\]
The gradient is zero almost everywhere on each level set. Summation over the intervals with endpoints
$2^i k$ and $2^{i+1}k$, $i\ge0$, therefore yields
\begin{equation}\label{eq:local-flux-tail}
\int_{B_R\cap\{|h_j|>k\}}|\nabla h_j|^{p-1}\,dx\le C_R k^{-\delta_0},
\qquad \delta_0=\frac{(p-1)(q-1)}{p}>0.
\end{equation}
For a measurable set $E\subset B_R$, the integral over $E\cap\{|h_j|\le k\}$ is bounded by
$(C_Rk)^{(p-1)/p}|E|^{1/p}$ by \eqref{eq:local-truncation-bound}.
Together with \eqref{eq:local-flux-tail}, this proves uniform integrability of $|\nabla h_j|^{p-1}$ on every fixed ball.

For each positive integer $k$, the truncations $T_k(h_j)$ are bounded in $W^{1,p}(B_R)$.
By the Rellich compactness theorem and a diagonal selection over the integer heights and radii, their limits exist
almost everywhere and are compatible under truncation. They thus define an extended real-valued function $h$.
The estimate \eqref{eq:local-height-tail} excludes infinite values on a set of positive Lebesgue measure:
for each integer $k$, the set where $|h|>k$ is contained, up to a null set, in the lower limit of the sets
$\{|h_j|\ge k\}$. At every point where $h$ is finite and all the truncations converge, convergence at an
integer height greater than $|h|$ implies $h_j\to h$. In particular, zero is a median of $h$ on $B_1$,
since $\mathbf{1}_{\{h>0\}}\le\liminf_j\mathbf{1}_{\{h_j>0\}}$ and the same relation holds for negative values.

To prove convergence of the gradients, subtract the equations for $h_i$ and $h_j$ and test with
$\eta T_\varepsilon(h_i-h_j)$. By \eqref{eq:local-flux-measure-bound} and the definition of $B$ in Section~\ref{sec:minima},
\begin{equation}\label{eq:local-difference-strip}
\int_{B_R\cap\{|h_i-h_j|<\varepsilon\}}B(\nabla h_i,\nabla h_j)\,dx\le C_R\varepsilon.
\end{equation}
Fix $s>0$ and $L>s$. Strict monotonicity of $A$ and continuity of $B$ give a positive minimum of $B(\xi,\zeta)$
on the compact set $\{(\xi,\zeta): |\xi|\le L,\ |\zeta|\le L,\ |\xi-\zeta|\ge s\}$.
Denote it by $b_{s,L}$. By \eqref{eq:local-flux-measure-bound} and \eqref{eq:local-difference-strip},
\[
\begin{aligned}
|B_R\cap\{|\nabla h_i-\nabla h_j|\ge s\}|
&\le 2C_R L^{-(p-1)}+|B_R\cap\{|h_i-h_j|\ge\varepsilon\}|\\
&\qquad +C_R\varepsilon/b_{s,L}.
\end{aligned}
\]
The middle term tends to zero as $i,j\to\infty$ for every $\varepsilon>0$.
Taking the upper limit in the indices, then letting $\varepsilon\downarrow0$ and $L\to\infty$, proves that
$\nabla h_j$ is Cauchy in measure on $B_R$. By another diagonal selection, $\nabla h_j$ converges almost
everywhere in $\R^n$ to a finite vector field.

Choose a sequence of heights tending to infinity for which the sets $\{|h|=k\}$ have Lebesgue measure zero
on every fixed ball. At each such height the gradients of $T_k(h_j)$ converge almost everywhere to the
restriction of the limiting vector field to $\{|h|<k\}$, extended by zero. By \eqref{eq:local-truncation-bound},
they also converge weakly in $L^p(B_R;\R^n)$ to that field. Since $T_k(h_j)\to T_k(h)$ in $L^p(B_R)$,
this identifies the field on $\{|h|<k\}$ with the Sobolev gradient of $T_k(h)$. The chain rule applied
at smaller heights gives the truncation property at every height and identifies the field with $\nabla h$.
This proves \eqref{eq:local-ae-convergence}. The uniform integrability proved above and Vitali's convergence
theorem now give \eqref{eq:local-flux-convergence}. The distributional equation for $h$ follows by testing
against functions in $C_c^\infty(\R^n)$ and passing to the limit.
\end{proof}

\begin{lemma}\label{lem:vanishing-measure}
Under the hypotheses of Lemma~\ref{lem:local-compactness}, assume that $|\nu_j|(B_R)\to0$
for every $R\ge1$. Then every limit $h$ obtained in that lemma belongs to $W^{1,p}_{\mathrm{loc}}(\R^n)$
and is a weak solution to $-\operatorname{div}A(\nabla h)=0$ in $\R^n$.
\end{lemma}

\begin{proof}
By \eqref{eq:local-flux-convergence}, the distributional equation for $h$ has zero right-hand side.
To establish the Sobolev regularity, fix $R\ge1$, use the cutoff $\eta$ from the preceding proof, and
for $k\ge1$ test the equation for $h_j$ with $\eta(T_{2k}(h_j)-T_k(h_j))$.
The gradient term containing $\eta$ is the $p$-energy on the set $\{k<|h_j|<2k\}$, with weight $\eta$.
The integral against $\nu_j$ tends to zero since the test function is bounded by $k$.
The term containing $\nabla\eta$ converges by \eqref{eq:local-ae-convergence} and \eqref{eq:local-flux-convergence},
since $T_{2k}-T_k$ is continuous and bounded. On the open height interval $k<|h|<2k$, the gradients of $h_j$
converge and the indicators of the corresponding intervals for $h_j$ tend to one.
Fatou's lemma consequently gives
\begin{equation}\label{eq:limit-height-band}
\int_{B_R\cap\{k<|h|<2k\}}|\nabla h|^p\,dx
\le C_R k\int_{B_{2R}\cap\{|h|>k\}}|\nabla h|^{p-1}\,dx.
\end{equation}
The restriction to $\{|h|>k\}$ on the right follows from the vanishing of $T_{2k}(h)-T_k(h)$ on its complement.
No test function depending on the untruncated limit is used in its distributional equation.
The generalized gradient vanishes almost everywhere on each level set of $h$, by locality for its truncations.

By Fatou's lemma in \eqref{eq:local-flux-tail}, the rightmost integral in \eqref{eq:limit-height-band}
is bounded by $C_R k^{-\delta_0}$. We improve the exponent in this estimate.
Suppose for some $0<\delta<1$ and every fixed $R\ge1$ that
\begin{equation}\label{eq:limit-flux-tail}
\int_{B_R\cap\{|h|>k\}}|\nabla h|^{p-1}\,dx\le C_R k^{-\delta}\qquad(k\ge1).
\end{equation}
Summing \eqref{eq:limit-height-band} on the dyadic intervals above height one yields
\begin{equation}\label{eq:improved-local-truncation}
\int_{B_R}|\nabla T_k(h)|^p\,dx\le C_R k^{1-\delta}\qquad(k\ge1).
\end{equation}
Here the energy below height one is finite by Lemma~\ref{lem:local-compactness}, and the sum up to the
first dyadic height greater than or equal to $k$ is bounded by a constant times $k^{1-\delta}$.
Since zero is a median of $h$ on $B_1$, \eqref{eq:median-sobolev} applies also to $T_k(h)$.
Combining it with \eqref{eq:improved-local-truncation}, we obtain
\[
|B_R\cap\{|h|\ge k\}|\le C_R k^{-(p-1+\delta)q}.
\]
Using this bound and \eqref{eq:improved-local-truncation} at height $2k$ in H\"{o}lder's inequality on
$B_R\cap\{k<|h|<2k\}$, we can replace the exponent $\delta$ in \eqref{eq:limit-flux-tail} by
\begin{equation}\label{eq:flux-tail-iteration}
\delta'=\frac{(p-1+\delta)q-(p-1)(1-\delta)}{p}
=\delta+\frac{(p-1+\delta)(q-1)}{p}.
\end{equation}
The passage from the estimate on a single interval to the tail estimate uses a convergent geometric series,
since $\delta'>0$. Each step holds on all fixed balls; the use of $B_{2R}$ in \eqref{eq:limit-height-band}
therefore does not require a bound uniform in $R$.

If $\delta_0>1$, no iteration is needed. Otherwise, start with any $0<\delta\le\delta_0$ with $\delta<1$.
Every step of \eqref{eq:flux-tail-iteration} increases the exponent by at least $(p-1)(q-1)/p$.
If a step yields exactly one, decrease that exponent to a number less than and sufficiently close to one;
then the next step yields an exponent greater than one. Thus in finitely many steps
\eqref{eq:limit-flux-tail} holds with some $\delta>1$.
Inserting this bound in \eqref{eq:limit-height-band} and summing over all dyadic intervals gives
\[
\int_{B_R}|\nabla h|^p\,dx<\infty.
\]
By the median condition and the Poincar\'{e} inequality, $T_k(h)$ is now bounded in $W^{1,p}(B_R)$
independently of $k$. Weak compactness and almost everywhere convergence as $k\to\infty$ give
$h\in W^{1,p}(B_R)$, with its Sobolev gradient equal to the generalized gradient.
As $R$ is arbitrary, $A(\nabla h)$ belongs to $L^{p/(p-1)}_{\mathrm{loc}}(\R^n;\R^n)$, and the
distributional equation extends by density to the weak equation. This proves the lemma.
\end{proof}

\begin{lemma}\label{lem:positive-limit}
Under the hypotheses of Lemma~\ref{lem:local-compactness}, suppose that $z_j\ge0$ almost everywhere,
$m_j\to m\in[0,\infty)$, and $\nu_j^-(B_R)\to0$ for every $R\ge1$, where $\nu_j^-$ is the negative part
of $\nu_j$. Set $Z=h+m$ for a limit $h$ as in Lemma~\ref{lem:local-compactness}.
Then either $Z=0$ almost everywhere in $\R^n$, or $Z>0$ almost everywhere in $\R^n$ and
$\log Z\in W^{1,p}_{\mathrm{loc}}(\R^n)$. In the latter case,
\begin{equation}\label{eq:logarithmic-limit-gradient}
\nabla\log Z=\frac{\nabla Z}{Z}\quad\text{almost everywhere in }\R^n.
\end{equation}
\end{lemma}

\begin{proof}
Since $z_j\to Z$ almost everywhere and $m$ is finite, $Z$ is nonnegative and finite almost everywhere.
The truncations of $Z$ belong to $W^{1,p}_{\mathrm{loc}}(\R^n)$, by the corresponding property of $h$.
Fix $0<\varepsilon\le1$ and a nonnegative cutoff $\eta\in C_c^\infty(\R^n)$.
The function $\eta^p(z_j+\varepsilon)^{1-p}$ is a bounded Sobolev test function for all sufficiently large $j$.
Differentiating it in the equation gives
\[
\begin{aligned}
(p-1)\int_{\R^n}\eta^p|\nabla\log(z_j+\varepsilon)|^p\,dx
&=p\int_{\R^n}\eta^{p-1}\frac{A(\nabla z_j)}{(z_j+\varepsilon)^{p-1}}\cdot\nabla\eta\,dx\\
&\qquad-\int_{\R^n}\frac{\eta^p}{(z_j+\varepsilon)^{p-1}}\,d\nu_j.
\end{aligned}
\]
The integrands are taken to be zero outside the support of the cutoff. By Young's inequality and
nonnegativity of the test function,
\begin{equation}\label{eq:local-log-estimate}
\int_{\R^n}\eta^p|\nabla\log(z_j+\varepsilon)|^p\,dx
\le C(p)\int_{\R^n}|\nabla\eta|^p\,dx
+C(p)\varepsilon^{1-p}\int_{\R^n}\eta^p\,d\nu_j^-.
\end{equation}
The limit in $j$ must be taken with $\varepsilon$ fixed.

Suppose $Z$ is not zero almost everywhere. There exists a measurable set $E$ of positive Lebesgue measure
in a fixed ball $B_{R_0}$, $R_0\ge1$, on which $Z$ is bounded above and bounded away from zero.
By almost everywhere convergence and Egorov's theorem, we may choose $E$ so that $z_j\to Z$ uniformly on $E$.
For sufficiently large $j$, the functions $\log(z_j+\varepsilon)$ are bounded on $E$ by a constant independent
of both $j$ and $0<\varepsilon\le1$.

Fix $R\ge R_0$ and take $\eta=1$ on $B_R$ with support in $B_{2R}$. For any $w\in W^{1,p}(B_R)$,
the Poincar\'{e} inequality with subtraction of its average on $B_R$ gives
\[
\|w\|_{L^p(B_R)}\le C(R,E,p)\bigl(\|\nabla w\|_{L^p(B_R)}+\|w\|_{L^p(E)}\bigr).
\]
Indeed, the absolute value of the average is bounded using its difference from $w$ on $E$ and the
$L^p(E)$ norm of $w$. Apply this estimate to $w=\log(z_j+\varepsilon)$.
For each fixed $\varepsilon$, \eqref{eq:local-log-estimate} and $\nu_j^-(B_{2R})\to0$ show that the
upper limit of the $W^{1,p}(B_R)$ norms as $j\to\infty$ is bounded by a constant independent of $\varepsilon$.
Weak compactness and the almost everywhere convergence of the logarithms then give
\[
\|\log(Z+\varepsilon)\|_{W^{1,p}(B_R)}\le C(R,E,p)\qquad(0<\varepsilon\le1),
\]
where the constant may also depend on the bounds for $Z$ on $E$.
Fatou's lemma as $\varepsilon\downarrow0$ excludes a set of positive measure on which $Z=0$.
The same norm bound and weak compactness give $\log Z\in W^{1,p}(B_R)$.
Since $R$ is arbitrary, these conclusions hold locally in $\R^n$.

To identify the gradient, for each integer $k>1$ apply the Sobolev chain rule to
$\log(\max\{k^{-1},T_k(Z)\})$. This function equals $T_{\log k}(\log Z)$ almost everywhere.
On $\{k^{-1}<Z<k\}$, its gradient is both $\nabla\log Z$ and $\nabla Z/Z$.
Taking the union of these sets gives \eqref{eq:logarithmic-limit-gradient}.
\end{proof}

\section{Rescaling at singular measure points}\label{sec:rescaling}

We choose radii at which the mass of the singular measure and the integral of the fluxes have a common
normalization. The flux term in the normalization gives the bounds required in
Lemma~\ref{lem:local-compactness}. The choice of radii also controls the growth of the limiting fluxes
at infinity, which allows us to exclude the vanishing of the limiting measure by
Lemma~\ref{lem:vanishing-measure}.

Let $X=(u-1)_+$, $Y=(v-1)_+$, and $\sigma=\mu_s^+$ be as in Section~\ref{sec:minima}, and assume $\sigma\ne0$.
As in Section~\ref{sec:local-compactness}, write $B_R=B(0,R)$. Fix $d_0$ with $n-p<d_0<n-1$.
For $x\in\Omega$ and $0<r<\operatorname{dist}(x,\partial\Omega)$, put
\begin{equation}\label{eq:mass-normalization}
M(r)=\sigma(B(x,r))+\frac{1}{r}\int_{B(x,r)}\bigl(|\nabla X|^{p-1}+|\nabla Y|^{p-1}\bigr)\,dy.
\end{equation}
The dependence of $M$ on $x$ is omitted while the center is fixed.

\begin{lemma}\label{lem:singular-rescaling}
For $\sigma$-almost every $x\in\Omega$, there is a sequence $r_j\downarrow0$ with the following properties.
Set $M_j=M(r_j)>0$ and define
\begin{equation}\label{eq:rescaled-height}
H_j=\left(\frac{M_j}{r_j^{n-p}}\right)^{1/(p-1)},\qquad
X^j(y)=\frac{X(x+r_jy)}{H_j},\qquad Y^j(y)=\frac{Y(x+r_jy)}{H_j}.
\end{equation}
Write $\Omega_j=(\Omega-x)/r_j$, and, for a locally finite measure $\tau$ on $\Omega$,
let $\tau^j$ be the measure on $\Omega_j$ defined by $\tau^j(E)=\tau(x+r_jE)/M_j$.
For each $R\ge1$ and all sufficiently large $j$,
\begin{gather}
\sigma^j(B_R)\le C R^{d_0},\qquad
\int_{B_R}\bigl(|\nabla X^j|^{p-1}+|\nabla Y^j|^{p-1}\bigr)\,dy\le C R^{d_0+1},\label{eq:rescaled-growth}\\
\sigma^j(B_1)+\int_{B_1}\bigl(|\nabla X^j|^{p-1}+|\nabla Y^j|^{p-1}\bigr)\,dy=1,\label{eq:rescaled-unit-mass}
\end{gather}
where $C=2^n$.
For each fixed $R\ge1$, $b^j(B_R)\to0$, where $b$ is given in Lemma~\ref{lem:minimum-measure}.
Passing to a subsequence, $\sigma^j\to\beta$ locally weakly in $\R^n$ for a nonnegative Radon measure $\beta$.
For each positive rational $t$,
\begin{gather}
-\operatorname{div}A(\nabla X^j)\to\beta,\qquad
-\operatorname{div}A(\nabla Y^j)\to\beta,\label{eq:rescaled-equations}\\
-\operatorname{div}A(\nabla\min\{X^j,tY^j\})\to f_t(x)\beta\label{eq:rescaled-minimum-equation}
\end{gather}
in distributions.
Moreover, for each $R\ge1$,
\begin{equation}\label{eq:rescaled-relative-vanishing}
\int_{B_R}G[X^j,Y^j]\,dy\to0.
\end{equation}
Here and below, local convergence on $\Omega_j$ means convergence on each fixed relatively compact subset of $\R^n$,
which is contained in $\Omega_j$ for all sufficiently large $j$.
The same radii and subsequence can be chosen for both orderings of $X$ and $Y$, with $f_t$ interpreted
according to the ordering.
\end{lemma}

\begin{proof}
Since $\sigma$ is concentrated on a set of zero $p$-capacity, it is concentrated on a set of zero
$d_0$-dimensional Hausdorff measure, by \cite[Theorem~2.26]{HKM}. The use of relative capacity here is valid
by considering a ball containing $\Omega$ and using domain monotonicity of capacity.
Consequently,
\begin{equation}\label{eq:infinite-upper-density}
\limsup_{r\downarrow0}\frac{\sigma(B(x,r))}{r^{d_0}}=\infty
\quad\text{for $\sigma$-almost every }x.
\end{equation}
Indeed, on the part of the carrying set where $\sigma(B(x,r))\le Lr^{d_0}$ for all $0<r<1/L$,
covering by balls of arbitrarily small sum of the $d_0$-powers of their radii, with centers in that part,
gives zero $\sigma$-measure. Taking the union over positive integers $L$ proves \eqref{eq:infinite-upper-density}.

Fix a point $x$ in the support of $\sigma$ satisfying \eqref{eq:infinite-upper-density} and choose $0<r_0<\operatorname{dist}(x,\partial\Omega)$.
The values of $M(r)/r^{d_0}$ are unbounded along the radii $2^{-k}r_0$, $k\ge0$, since the same is true of
$\sigma(B(x,r))/r^{d_0}$ by monotonicity of the ball masses. Choose a subsequence $r_j$ of these radii such that
\begin{equation}\label{eq:record-radii}
\frac{M(r_j)}{r_j^{d_0}}\to\infty,\qquad
\frac{M(s)}{s^{d_0}}\le\frac{M(r_j)}{r_j^{d_0}}
\end{equation}
for every dyadic radius $s=2^{-k}r_0$ with $r_j\le s\le r_0$.
For a dyadic multiplier $R=2^k\ge1$ such that $Rr_j\le r_0$, \eqref{eq:record-radii} gives
$M(Rr_j)\le R^{d_0}M_j$. The change of variables in \eqref{eq:rescaled-height} yields
\[
\int_{B_R}|\nabla X^j|^{p-1}\,dy
=\frac{1}{r_jM_j}\int_{B(x,Rr_j)}|\nabla X|^{p-1}\,dy,
\]
and the corresponding identity holds for $Y^j$.
Thus \eqref{eq:rescaled-growth} holds with constant one at the dyadic multipliers, and
\eqref{eq:rescaled-unit-mass} follows directly from \eqref{eq:mass-normalization}.
For general $R\ge1$, using the next larger dyadic multiplier proves \eqref{eq:rescaled-growth}
with $C=2^n$, since $d_0+1<n$.
Local boundedness of the masses of $\sigma^j$ gives the asserted subsequential weak convergence.

We now specify the additional conditions on the center $x$ used for the equations.
If $\tau$ is a locally finite signed measure with $|\tau|$ mutually singular with $\sigma$, the differentiation theorem
for Radon measures gives, at $\sigma$-almost every $x$,
\[
\lim_{r\downarrow0}\frac{|\tau|(B(x,r))}{\sigma(B(x,r))}=0.
\]
The open-ball form of this differentiation statement (and the one for $f_t$ below)
follows from the closed-ball form by continuity from below.
At such a point in the support of $\sigma$, \eqref{eq:rescaled-growth} implies
\begin{equation}\label{eq:rescaled-negligible-measure}
|\tau^j|(B_R)=\frac{|\tau|(B(x,Rr_j))}{\sigma(B(x,Rr_j))}\,\sigma^j(B_R)\to0
\end{equation}
for every $R\ge1$. We apply this observation to the common diffuse bound $b$ from
Lemma~\ref{lem:minimum-measure}, the diffuse measures $\rho_{W_t}^{\mathrm{dif}}$ from Corollary~\ref{cor:minimum-singular-part},
for positive rational $t$, and the absolutely continuous measure $G[X,Y]\,dx$ from Lemma~\ref{lem:relative-energy}.
These are all mutually singular with $\sigma$ in total variation because $\sigma$ is concentrated on a set
of zero capacity. In addition, the differentiation theorem applied to the bounded functions $f_t$ yields
\begin{equation}\label{eq:rescaled-density-differentiation}
\frac{1}{M_j}\int_{B(x,Rr_j)}|f_t(y)-f_t(x)|\,d\sigma(y)\to0.
\end{equation}
All these conditions, together with the bounds and order relations for $f_t$ in Corollary~\ref{cor:minimum-singular-part},
hold outside a single set of zero $\sigma$-measure, since only countably many parameters are used.
Taking the intersection of these full-measure sets for both orderings imposes the conditions simultaneously.
The record radii and the subsequence for $\sigma^j$ are unchanged because \eqref{eq:mass-normalization} is symmetric.

By homogeneity of $A$, the measure $-\operatorname{div}A(\nabla X^j)$ on $\Omega_j$ is $(b_X)^j+\sigma^j$;
the factor in the change of variables is $r_j^{p-n}/H_j^{p-1}=1/M_j$. The same calculation for $Y^j$ and
$\min\{X^j,tY^j\}$ gives the rescalings of their measures in \eqref{eq:positive-equation} and
\eqref{eq:minimum-decomposition}, respectively. Since $|b_X|$ and $|b_Y|$ are bounded by $b$,
\eqref{eq:rescaled-negligible-measure} and \eqref{eq:rescaled-density-differentiation} prove
\eqref{eq:rescaled-equations} and \eqref{eq:rescaled-minimum-equation}.
By \eqref{eq:rescaled-height} and \eqref{eq:relative-density},
\[
\int_{B_R}G[X^j,Y^j]\,dy
=\frac{1}{M_j}\int_{B(x,Rr_j)}G[X,Y]\,dz,
\]
where the factor is $r_j^{p-n}H_j^{1-p}=1/M_j$. Thus \eqref{eq:rescaled-relative-vanishing} follows
from \eqref{eq:rescaled-negligible-measure}.

\end{proof}

\begin{lemma}\label{lem:nonzero-limit-measure}
For $x$ and a sequence as in Lemma~\ref{lem:singular-rescaling}, let $m_j$ and $n_j$ be medians of $X^j$ and $Y^j$
on $B_1$, respectively. After passage to a further subsequence, there exist functions $h_X$ and $h_Y$, finite almost
everywhere in $\R^n$, with local Sobolev truncations, such that
\begin{gather}
X^j-m_j\to h_X,\qquad Y^j-n_j\to h_Y,\qquad
\nabla X^j\to\nabla h_X,\qquad\nabla Y^j\to\nabla h_Y\label{eq:rescaled-centered-convergence}
\end{gather}
almost everywhere in $\R^n$, and
\begin{equation}\label{eq:rescaled-flux-convergence}
A(\nabla X^j)\to A(\nabla h_X),\qquad A(\nabla Y^j)\to A(\nabla h_Y)
\quad\text{in }L^1_{\mathrm{loc}}(\R^n;\R^n).
\end{equation}
Both limiting fluxes have negative divergence $\beta$, and $\beta\ne0$.
If $m_j\to m<\infty$, then $h_X+m$ is positive almost everywhere and its logarithm belongs to
$W^{1,p}_{\mathrm{loc}}(\R^n)$; the corresponding conclusion holds for $h_Y$ when $n_j$ has a finite limit.
\end{lemma}

\begin{proof}
The bounds in \eqref{eq:rescaled-growth} do not give local $p$-integrability of the gradients of $X^j$ and $Y^j$.
To apply Section~\ref{sec:local-compactness}, we first approximate the rescaled functions by Sobolev truncations.
For fixed $j$ and $l>0$, put $z_{j,l}=T_l(X)(x+r_j\,\cdot)/H_j$. By \eqref{eq:positive-truncation},
\[
-\operatorname{div}A(\nabla z_{j,l})=(b_{X,l})^j+(\lambda_{u,l+1}^+)^j.
\]
The second measure is nonnegative and converges locally weakly to $\sigma^j$ as $l\to\infty$ for each fixed $j$.
The first is bounded in total variation by $b^j$, independently of $l$.
For each integer $1\le R\le j$ with $\overline{B}_{R+1}\subset\Omega_j$, choose a cutoff between zero and one,
equal to one on $\overline{B}_R$ and supported in $B_{R+1}$.
Testing the convergence with these finitely many cutoffs, we may take $l=l_j$ large enough that
\begin{equation}\label{eq:rescaled-truncation-measures}
(\lambda_{u,l_j+1}^+)^j(B_R)\le\sigma^j(B_{R+1})+1/j
\end{equation}
for all such integers $R$. Increase $l_j$ if necessary so that $l_j/H_j>m_j$ and
\begin{equation}\label{eq:rescaled-truncation-errors}
\begin{aligned}
|\{X^j\ne z_{j,l_j}\}\cap B_j\cap\Omega_j|&<2^{-j},\\
\int_{B_j\cap\Omega_j}|A(\nabla X^j)-A(\nabla z_{j,l_j})|\,dy&<2^{-j}.
\end{aligned}
\end{equation}
These bounds hold for all sufficiently large $l_j$ because $X^j$ is finite almost everywhere and its flux
is integrable on $\Omega_j$.
The original median $m_j$ is also a median of $z_{j,l_j}$, since the upper truncation height exceeds $m_j$.

The sequence $z_{j,l_j}$ satisfies \eqref{eq:local-flux-measure-bound}: its gradient is bounded pointwise
in norm by $|\nabla X^j|$, and \eqref{eq:rescaled-truncation-measures} bounds the measure on each fixed ball
by $b^j(B_R)+\sigma^j(B_{R+1})+1/j$ for integer $R$ and all sufficiently large $j$.
These quantities are bounded by \eqref{eq:rescaled-growth} and \eqref{eq:rescaled-negligible-measure}.
Moreover, the negative part of the measure of $z_{j,l_j}$ is bounded by $b^j$ and tends to zero on each fixed ball.
We construct a sequence of truncations of $Y^j$ with the same properties and medians $n_j$.
On the balls $B_{R_j}\subset\Omega_j$, where $R_j=\operatorname{dist}(x,\partial\Omega)/r_j\to\infty$,
we apply Lemma~\ref{lem:local-compactness} successively to the two sequences.
By the Borel--Cantelli lemma and the first line of \eqref{eq:rescaled-truncation-errors}, at almost every fixed point
the truncations equal the untruncated functions for all sufficiently large indices. On the set where
$X^j\le l_j/H_j$, their generalized gradients agree almost everywhere, including on the equality set
where the gradients vanish. The same holds for the truncations of $Y^j$. The second line transfers the strong convergence of the fluxes to
$X^j$ and $Y^j$. This proves \eqref{eq:rescaled-centered-convergence} and \eqref{eq:rescaled-flux-convergence}.
The distributional equations for the two limiting fluxes now follow from \eqref{eq:rescaled-equations}.

Suppose that $\beta=0$. Since $\sigma^j$ are nonnegative, local weak convergence to zero implies
$\sigma^j(B_R)\to0$ for each $R\ge1$, by testing with a compactly supported function equal to one on $B_R$.
Hence \eqref{eq:rescaled-truncation-measures} and \eqref{eq:rescaled-negligible-measure} show that the measures
of both truncation sequences tend locally to zero in total variation. Lemma~\ref{lem:vanishing-measure}
then gives $h_X,h_Y\in W^{1,p}_{\mathrm{loc}}(\R^n)$ and both functions are weak $p$-harmonic functions in $\R^n$.
In view of \eqref{eq:rescaled-growth} and \eqref{eq:rescaled-flux-convergence},
\begin{equation}\label{eq:limit-flux-growth}
\int_{B_R}\bigl(|\nabla h_X|^{p-1}+|\nabla h_Y|^{p-1}\bigr)\,dy\le C R^{d_0+1}\qquad(R\ge1).
\end{equation}

We use the interior gradient estimate for a weak $p$-harmonic function $w$ in a neighborhood of $\overline{B}_R$ in the form
\begin{equation}\label{eq:gradient-low-moment}
\|\nabla w\|_{L^{\infty}(B_{R/2})}
\le C(n,p)\left(\frac{1}{|B_R|}\int_{B_R}|\nabla w|^{p-1}\,dy\right)^{1/(p-1)}.
\end{equation}
The classical interior estimate for scalar weak $p$-harmonic functions,
\[
\|\nabla w\|_{L^{\infty}(B_{R/2})}
\le C(n,p)\left(\frac{1}{|B_R|}\int_{B_R}|\nabla w|^p\,dy\right)^{1/p},
\]
follows from \cite[Proposition~3.3]{DiBenedetto} with $\varepsilon=0$ and $\delta=1/2$.
The structural constants for the $p$-Laplace field depend only on $p$.

To lower the exponent, write $d(y)=R-|y|$ and set
\[
S=\operatorname*{ess\,sup}_{y\in B_R}d(y)^{n/(p-1)}|\nabla w(y)|.
\]
This is finite by the preceding estimate, since $w$ is $p$-harmonic in a neighborhood of $\overline{B}_R$.
For almost every $y\in B_R$, apply that estimate on $B(y,d(y)/2)$, where $d\ge d(y)/2$, and use the Lebesgue point property to obtain
\[
\begin{aligned}
d(y)^{np/(p-1)}|\nabla w(y)|^p
&\le C d(y)^{n/(p-1)}\int_{B(y,d(y)/2)}|\nabla w|^p\,dz\\
&\le CS\int_{B_R}|\nabla w|^{p-1}\,dz.
\end{aligned}
\]
Taking the essential supremum gives $S^{p-1}\le C\int_{B_R}|\nabla w|^{p-1}\,dz$ if $S>0$.
Since $d\ge R/2$ on $B_{R/2}$, \eqref{eq:gradient-low-moment} follows (also if $S=0$).

Applying \eqref{eq:gradient-low-moment} to $h_X$ and $h_Y$ and using \eqref{eq:limit-flux-growth}, we obtain
\[
\|\nabla h_X\|_{L^{\infty}(B_{R/2})}+\|\nabla h_Y\|_{L^{\infty}(B_{R/2})}
\le C R^{(d_0+1-n)/(p-1)}.
\]
As $d_0<n-1$, both gradients vanish in $\R^n$ by letting $R\to\infty$.
On the other hand, \eqref{eq:rescaled-unit-mass} and \eqref{eq:rescaled-flux-convergence}, together with
$\sigma^j(B_1)\to0$, imply
\[
\int_{B_1}\bigl(|\nabla h_X|^{p-1}+|\nabla h_Y|^{p-1}\bigr)\,dy=1.
\]
This contradiction proves $\beta\ne0$.

If $m_j\to m<\infty$, the nonnegative Sobolev truncations used above have vanishing negative measure parts
on each fixed ball. Hence Lemma~\ref{lem:positive-limit} applies to their finite limit $h_X+m$.
The alternative $h_X+m=0$ almost everywhere is incompatible with $-\operatorname{div}A(\nabla h_X)=\beta\ne0$.
Thus the stated positivity and logarithmic regularity hold. The argument for $h_Y$ is identical.
\end{proof}

\section{Preservation of the singular measure}\label{sec:preservation}

We prove that the upper bound in Corollary~\ref{cor:minimum-singular-part} is attained at multiplier one.
The relative energy estimate identifies the rescaled limits when their medians remain bounded.
If the larger median diverges, ordering the medians selects the same branch for every fixed rational
multiplier below one. The order of the singular measures then identifies the measure at multiplier one.

\begin{theorem}\label{thm:preservation}
Let $u$ and $v$ be renormalized solutions to \eqref{eq:problem} with the same datum $\mu$.
Set $X=(u-1)_+$, $Y=(v-1)_+$, and $W=\min\{X,Y\}$.
Then
\begin{equation}\label{eq:preservation}
\frac{1}{k}|\nabla W_k|^p\,dx\to\mu_s^+
\end{equation}
locally weakly as $k\to\infty$. In particular, the capacity-singular part of
$-\operatorname{div}A(\nabla W)$ is $\mu_s^+$.
\end{theorem}

\begin{proof}
Write $\sigma=\mu_s^+$. By \eqref{eq:ordered-self-energy} and \eqref{eq:minimum-decomposition},
it suffices to prove $f_1=1$ $\sigma$-almost everywhere. If $\sigma=0$, the conclusion follows from
\eqref{eq:minimum-decomposition}. Otherwise, fix a point $x$ satisfying the conditions of
Lemma~\ref{lem:singular-rescaling} and the bounds and order relations in Corollary~\ref{cor:minimum-singular-part}
for both orderings of $X$ and $Y$ and all positive rational parameters. These conditions hold at
$\sigma$-almost every point. Take the common subsequence in Lemma~\ref{lem:nonzero-limit-measure}.
Passing to a further subsequence and interchanging $X$ and $Y$ if necessary, assume $m_j\ge n_j$
and that both medians converge in $[0,\infty]$. This leaves $W$ unchanged. We use $f_t$ for the chosen ordering.

Suppose first that $m_j\to m<\infty$, so that $n_j\to n_*<\infty$.
Set $P=h_X+m$ and $Q=h_Y+n_*$.
By Lemma~\ref{lem:nonzero-limit-measure}, $X^j\to P$ and $Y^j\to Q$ almost everywhere,
$P,Q>0$ almost everywhere, and $\log P,\log Q\in W^{1,p}_{\mathrm{loc}}(\R^n)$.
The fluxes $A(\nabla P)$ and $A(\nabla Q)$ both have negative divergence $\beta\ne0$.
As $P,Q>0$ almost everywhere, \eqref{eq:rescaled-centered-convergence},
\eqref{eq:rescaled-relative-vanishing}, and Fatou's lemma imply
$\int_{B_R}G[P,Q]\,dy=0$ for every $R\ge1$. Strict monotonicity gives
$Q\nabla P=P\nabla Q$ almost everywhere.

By \eqref{eq:logarithmic-limit-gradient},
\[
\nabla(\log P-\log Q)=0\quad\text{almost everywhere in }\R^n.
\]
The Poincar\'{e} inequality on balls and the connectedness of $\R^n$ imply $P=CQ$ almost everywhere for a constant $C>0$.
By the chain rule for truncations and the homogeneity of $A$, the distributional equations give
$\beta=C^{p-1}\beta$. Since $\beta\ne0$, one has $C=1$.
Thus $P=Q>0$ almost everywhere. For each rational $0<t<1$, we obtain $X^j-tY^j\to(1-t)P>0$
almost everywhere.

If instead $m_j\to\infty$, then $m_j-tn_j\ge(1-t)m_j\to\infty$ for the same range of $t$.
By \eqref{eq:rescaled-centered-convergence}, $X^j-tY^j\to\infty$ almost everywhere.

In either case, for each rational $0<t<1$ we have $X^j>tY^j$ eventually at almost every point.
By locality of Sobolev truncations and \eqref{eq:rescaled-centered-convergence},
\begin{equation}\label{eq:rescaled-minimum-flux}
A(\nabla\min\{X^j,tY^j\})\to t^{p-1}A(\nabla h_Y)
\quad\text{almost everywhere in }\R^n.
\end{equation}
The norms on the left are bounded by $|A(\nabla X^j)|+t^{p-1}|A(\nabla Y^j)|$, a locally uniformly
integrable sequence by \eqref{eq:rescaled-flux-convergence}. Thus the convergence holds in
$L^1_{\mathrm{loc}}(\R^n;\R^n)$ by Vitali's theorem.

Comparing negative divergences with \eqref{eq:rescaled-minimum-equation} gives $f_t(x)\beta=t^{p-1}\beta$.
Since $\beta\ne0$, Corollary~\ref{cor:minimum-singular-part} yields
\[
t^{p-1}=f_t(x)\le f_1(x)\le1.
\]
Letting rational $t$ increase to one proves the claim. Now \eqref{eq:minimum-decomposition} identifies
the capacity-singular part and \eqref{eq:ordered-self-energy} gives \eqref{eq:preservation}.

\end{proof}

\section{Proof of the uniqueness theorem}\label{sec:uniqueness}

\begin{proof}[Proof of the uniqueness theorem]
Let $u$ and $v$ be renormalized solutions to \eqref{eq:problem} with the same datum $\mu$.
We first prove that
\begin{equation}\label{eq:asymptotic-gradient-agreement}
\lim_{k\to\infty}\frac{1}{k}\int_{\Omega}|\nabla T_k(u)-\nabla T_k(v)|^p\,dx=0.
\end{equation}
Set $X=(u-1)_+$, $Y=(v-1)_+$, $W=\min\{X,Y\}$, and $\sigma=\mu_s^+$.
By \eqref{eq:positive-energy} and \eqref{eq:preservation}, $\gamma_X=\gamma_Y=\gamma_W=\sigma$.
Applying Lemma~\ref{lem:ordered-energy} with $Z=W$ and $P=X,Y$ shows that both
$k^{-1}D_F(\nabla P_k,\nabla W_k)\,dx$ converge locally weakly to zero.

By Young's inequality and the chain rule for the minimum, both divergences are bounded above by
$C(p)(|\nabla X_k|^p+|\nabla Y_k|^p)$ almost everywhere. Hence the local convergence implies convergence of
the total integrals divided by $k$. Indeed, given $\varepsilon>0$, choose $\varphi\in C_c^\infty(\Omega)$
with $0\le\varphi\le1$ and $\int_{\Omega}(1-\varphi)\,d\sigma<\varepsilon$. By the narrow convergence
in \eqref{eq:positive-energy},
\[
\lim_{k\to\infty}\frac{1}{k}\int_{\Omega}(1-\varphi)(|\nabla X_k|^p+|\nabla Y_k|^p)\,dx
=2\int_{\Omega}(1-\varphi)\,d\sigma<2\varepsilon.
\]
Letting $\varepsilon\downarrow0$ after taking the limit in the integral against $\varphi$ gives
\begin{equation}\label{eq:global-bregman-vanishing}
\lim_{k\to\infty}\frac{1}{k}\int_{\Omega}
\bigl(D_F(\nabla X_k,\nabla W_k)+D_F(\nabla Y_k,\nabla W_k)\bigr)\,dx=0.
\end{equation}

Set $p'=p/(p-1)$ and $J(\xi,\zeta)=|\xi-\zeta|^p+|A(\xi)-A(\zeta)|^{p'}$.
For every $\varepsilon>0$ there exists $C_\varepsilon$ such that
\begin{equation}\label{eq:final-convexity}
J(\xi,\zeta)\le\varepsilon(|\xi|^p+|\zeta|^p)+C_\varepsilon D_F(\xi,\zeta).
\end{equation}
Indeed, on the compact set $|\xi|^p+|\zeta|^p=1$, the divergence has a positive minimum on the closed
subset where $J\ge\varepsilon$, provided it is nonempty, since $D_F=0$ implies $J=0$.
As $J$ is bounded on the compact set, the estimate there follows, and positive $p$-homogeneity gives
\eqref{eq:final-convexity} for all $\xi,\zeta\in\R^n$.

Since $\nabla W_k$ equals one of the two gradients almost everywhere, symmetry of $J$ gives
\[
J(\nabla X_k,\nabla Y_k)=J(\nabla X_k,\nabla W_k)+J(\nabla Y_k,\nabla W_k).
\]
Apply \eqref{eq:final-convexity} to the two terms on the right, integrate, and divide by $k$.
By \eqref{eq:positive-energy}, \eqref{eq:global-bregman-vanishing}, and
$|\nabla W_k|^p\le|\nabla X_k|^p+|\nabla Y_k|^p$, we obtain
\[
\limsup_{k\to\infty}\frac{1}{k}\int_\Omega J(\nabla X_k,\nabla Y_k)\,dx
\le 6\varepsilon\sigma(\Omega).
\]
Letting $\varepsilon\downarrow0$ shows that the limit is zero.

Repeat the argument for $-u$ and $-v$. In the decomposition
\[
T_{k+1}(u)=T_1(u)+T_k((u-1)_+)-T_k((-u-1)_+),
\]
at most one of the three gradients on the right is nonzero at almost every point.
Thus the same decomposition holds for the fluxes by oddness of $A$.
The fixed central terms have finite energy, so the triangle inequality yields
\eqref{eq:asymptotic-gradient-agreement} and the corresponding flux limit
\[
\lim_{k\to\infty}\frac{1}{k}\int_{\Omega}|A(\nabla T_k(u))-A(\nabla T_k(v))|^{p'}\,dx=0.
\]

The criterion in \cite[Theorem~10.4]{DMOP} now applies by \eqref{eq:asymptotic-gradient-agreement}.
For completeness, we give a direct proof using the flux limit.
Fix $\kappa>0$. For $\ell>0$, set
\[
\zeta_\ell(s)=\min\{1,(2-|s|/\ell)_+\},\qquad
\Phi_\ell=\zeta_\ell(u)\zeta_\ell(v)T_\kappa(u-v).
\]
The map $(s,t)\mapsto \zeta_\ell(s)\zeta_\ell(t)T_\kappa(s-t)$ is Lipschitz and vanishes at $(0,0)$.
Its composition with the Sobolev pair $(T_{2\ell}(u),T_{2\ell}(v))$ belongs to $W_0^{1,p}(\Omega)\cap L^{\infty}(\Omega)$
and equals $\Phi_\ell$ quasi-everywhere.
In particular, $\Phi_\ell$ vanishes on the level sets carrying $\lambda_{u,2\ell}^{\pm}$ and $\lambda_{v,2\ell}^{\pm}$.
The two integrals against $\mu_0$ in \eqref{eq:truncation} also agree, since $\Phi_\ell=0$ whenever
$|u|\ge2\ell$ or $|v|\ge2\ell$.
Subtracting the two equations at height $2\ell$, with $\Phi_\ell$ as test function, therefore gives
\[
\int_{\Omega}(A(\nabla T_{2\ell}(u))-A(\nabla T_{2\ell}(v)))\cdot\nabla\Phi_\ell\,dx=0.
\]
On $G_\ell=\{|u|<2\ell,\ |v|<2\ell\}$, the gradients of the truncations equal the generalized gradients.
On its complement, $\nabla\Phi_\ell=0$ almost everywhere by the vanishing of the gradient on level sets.
Expanding $\nabla\Phi_\ell$ on $G_\ell$ and using $|T_\kappa(u-v)|\le \kappa$, $0\le \zeta_\ell\le1$, and $|\zeta_\ell'|\le1/\ell$, we obtain
\begin{equation}\label{eq:uniqueness-cutoff-test}
\begin{aligned}
&\int_{G_\ell\cap\{|u-v|<\kappa\}}\zeta_\ell(u)\zeta_\ell(v)B(\nabla u,\nabla v)\,dx\\
&\quad\le\frac{\kappa}{\ell}\int_{G_\ell}|A(\nabla u)-A(\nabla v)|(|\nabla u|+|\nabla v|)\,dx.
\end{aligned}
\end{equation}

On $G_\ell$ the fluxes agree with those of the truncations at height $2\ell$.
By H\"{o}lder's inequality, the right-hand side of \eqref{eq:uniqueness-cutoff-test} is at most
\[
\kappa\left(\frac{1}{\ell}\int_{G_\ell}|A(\nabla u)-A(\nabla v)|^{p'}\,dx\right)^{1/p'}
\left(\frac{1}{\ell}\int_{G_\ell}(|\nabla u|+|\nabla v|)^p\,dx\right)^{1/p}.
\]
The first factor after $\kappa$ tends to zero by the flux limit just proved, and the second is bounded by
\eqref{eq:energy-bound}.

Since $u$ and $v$ are finite almost everywhere,
Fatou's lemma applied to \eqref{eq:uniqueness-cutoff-test} gives
\[
\int_{\{|u-v|<\kappa\}}B(\nabla u,\nabla v)\,dx=0.
\]
Strict monotonicity gives $\nabla u=\nabla v$ almost everywhere on $\{|u-v|<\kappa\}$.
Thus on $G_\ell$ the term in $\nabla\Phi_\ell$ obtained by differentiating $T_\kappa(u-v)$ vanishes
by the chain rule for the two truncations at height $2\ell$. Only the derivatives of the cutoffs remain,
so \eqref{eq:energy-bound} gives
\[
\int_{\Omega}|\nabla\Phi_\ell|^p\,dx
\le\frac{C(p)\kappa^p}{\ell^p}\int_{G_\ell}(|\nabla u|+|\nabla v|)^p\,dx\le C\kappa^p \ell^{1-p}.
\]
Since $p>1$, the right-hand side tends to zero. The Poincar\'e inequality for $W_0^{1,p}(\Omega)$
then gives $\Phi_\ell\to0$ in $L^p(\Omega)$. On the other hand, $\Phi_\ell\to T_\kappa(u-v)$ almost everywhere.
Hence $T_\kappa(u-v)=0$ almost everywhere, and therefore $u=v$ almost everywhere in $\Omega$.
\end{proof}

\enlargethispage{5\baselineskip}
\section*{Acknowledgments}
This work was supported by JSPS KAKENHI Grant Numbers 21K03281 and 23H03798.
The author used ChatGPT (OpenAI) to assist in the development and examination of the mathematical
arguments, the investigation of related literature, and the preparation of the manuscript.
The author takes full responsibility for the mathematical content and the final manuscript.

\section*{Data availability statement}
No datasets were generated or analyzed during the current study.

\end{document}